\documentclass[11pt]{article}

\usepackage[margin=1in]{geometry}
\usepackage{amsmath,amssymb,amsthm,mathtools,bm}
\usepackage{booktabs}
\usepackage{enumitem}
\usepackage[numbers,sort&compress]{natbib}
\usepackage{xcolor}
\usepackage[hidelinks]{hyperref}
\usepackage[nameinlink,noabbrev]{cleveref}
\usepackage{microtype}

\numberwithin{equation}{section}

\hypersetup{
  pdftitle={Tight Complexity of Randomly Permuted Coordinate Descent},
  pdfauthor={Xiao Li, Ruoyu Sun},
  pdfsubject={Tight worst-case expected-function complexity of randomly permuted coordinate descent},
  pdfkeywords={coordinate descent, random permutation, worst-case complexity, Gauss--Seidel, random reshuffling}
}

\newtheorem{theorem}{Theorem}[section]
\newtheorem{lemma}[theorem]{Lemma}
\newtheorem{corollary}[theorem]{Corollary}
\newtheorem{proposition}[theorem]{Proposition}
\newtheorem{remark}[theorem]{Remark}

\crefname{theorem}{Theorem}{Theorems}
\crefname{lemma}{Lemma}{Lemmas}
\crefname{corollary}{Corollary}{Corollaries}
\crefname{proposition}{Proposition}{Propositions}
\crefname{remark}{Remark}{Remarks}
\crefname{conjecture}{Conjecture}{Conjectures}

\newcommand{\R}{\mathbb{R}}
\newcommand{\E}{\mathbb{E}}

\newcommand{\one}{\mathbf{1}}

\newcommand{\Diag}{\operatorname{Diag}}
\newcommand{\diag}{\operatorname{diag}}
\newcommand{\tr}{\operatorname{tr}}
\newcommand{\norm}[1]{\left\lVert #1\right\rVert}
\newcommand{\RP}{\mathrm{RPCD}}
\newcommand{\RC}{\mathrm{RCD}}
\newcommand{\Qclass}{\mathcal Q}
\newcommand{\kappaCD}{\kappa_{\mathrm{CD}}}

\title{Tight Complexity of Randomly Permuted Coordinate Descent}
\author{
	Xiao Li\thanks{
		School of Data Science, The Chinese University of Hong Kong, Shenzhen.
		Email: \texttt{lixiao@cuhk.edu.cn}.
	}
	\and
	Ruoyu Sun\thanks{
		School of Data Science, The Chinese University of Hong Kong, Shenzhen.
		Email: \texttt{sunruoyu@cuhk.edu.cn}.
	}
}
\date{}

\begin{document}
\maketitle

\begin{abstract}
Coordinate descent (CD) is a widely used method for large-scale optimization, which encompasses cyclic CD (CCD), with-replacement randomized CD (RCD), and randomly permuted CD (RPCD) as important variants. CCD can be at least $O\!\left(n^2\right)$ times slower than RCD for minimizing smooth strongly convex functions \cite{SunYe2021WorstCaseCyclic}, where $n$ is the problem dimension. Sun, Luo, and Ye \cite{SunLuoYe2020RandomPermutation} later derived an upper complexity bound for RPCD still containing an extra factor of \(n\) relative to RCD and conjectured that RPCD may be as fast as RCD in terms of iteration complexity.
In this paper, we close this gap by establishing that for general smooth strongly convex functions,
the iteration complexity of RPCD is 
$ 
\Theta\!\left(\kappa_{\mathrm{CD}}\log(1/\varepsilon)\right)
$. Here, $\kappa_{\mathrm{CD}}$ represents a certain coordinate-descent condition number that
was commonly used to describe the convergence speed of RCD,  and $\varepsilon$ is the target accuracy. 
This complexity matches that of RCD, therefore implying that using random permutation of RPCD closes the (at least) $O\!\left(n^2\right)$-gap of CCD with RCD. 
Our key technical ingredient is a Moreau envelope analysis framework, which may be of independent interest.

 

%

\end{abstract}


\section{Introduction}
\label{sec:introduction}

Coordinate descent (CD) methods minimize an objective by updating one coordinate at a time, which is a classic optimization method and widely applied in large-scale optimization. 
The convergence 
\citep{LuoTseng1992Coordinate,GrippoSciandrone2000GaussSeidel,Tseng2001BlockCD} and the iteration complexity 
of CD methods \cite{Nesterov2012Coordinate} have been extensively studied; see, e.g., \citet{Wright2015Coordinate} for a survey.  

With-replacement randomized CD (RCD) samples a coordinate
uniformly and independently at every update. Its independence supports
a simple conditional expectation analysis and a mature theory of
iteration complexity
\citep{Nesterov2012Coordinate,RichtarikTakac2014RBCD,LuXiao2015RBCD,
FercoqRichtarik2015APPROX,QuRichtarik2016ArbitraryI,
NesterovStich2017AcceleratedCD}.
For smooth strongly convex functions, uniform RCD with coordinate
stepsizes $1/L_i$ achieves an iteration complexity of
$O(\kappaCD\log(1/\varepsilon))$
\citep{Nesterov2012Coordinate}, where $\kappaCD$ is 
a coordinate-normalized
condition number defined in \cref{sec:preliminaries}, and one iteration/epoch
corresponds to $n$ coordinate updates.
For a strongly convex quadratic function, diagonal normalization leads to a
unit-diagonal Hessian $Q$, and this condition number becomes
$\kappaCD=\lambda_{\mathrm{avg}}(Q)/\lambda_{\min}(Q)
=1/\lambda_{\min}(Q)$.


Cyclic CD (CCD) is the most classical version of CD, which can be viewed as an extension of Gauss-Seidel method. 
Earlier works analyzed the iteration complexity of CCD
\citep{SahaTewari2013Cyclic,BeckTetruashvili2013BCD,SunHong2015ImprovedCyclic,LiEtAl2018FasterCyclic},
but the obtained iteration complexity bounds are worse
than that of RCD. 
The work \citep{SunYe2021WorstCaseCyclic} proved that CCD can be
$O(n^2)$ times slower than RCD
on a class of strongly convex quadratic problems, which also implies that CCD can be at least $O(n^2)$ times slower than RCD in terms of worst-case iterate complexity. 
This counter-intuitive result indicates that the update order
has a large impact on the convergence speed.

Randomly permuted CD (RPCD) draws a random permutation at each epoch
and updates the coordinates following the order in this permutation. 
Random permutation is arguably one of the most popular update orders for coordinate descent-type methods.
This is because random permutation is more hardware friendly than RCD, and empirically, RPCD is observed to be slightly faster than RCD. 
Unfortunately, a tight iteration complexity
of RPCD is still unknown, and whether RPCD is faster than RCD
is also unknown. 
\citet{LeeWright2019RandomPermutations,WrightLee2020Analyzing}
analyzed the worst-case examples of \cite{SunYe2021WorstCaseCyclic}
and proved that for this family of functions, RPCD is faster than RCD. 
The work \cite{SunLuoYe2020RandomPermutation} proved that
for strongly convex quadratic functions, the expected iterate of RPCD has an iteration complexity of $O( n \kappaCD\log(1/\varepsilon))$.
This upper complexity bound is still $n$ times worse than that of RCD, and it is unknown whether this gap can be removed even for quadratic functions.  

\paragraph{Contributions.}
In this work, following the convention of \cite{Nesterov2012Coordinate}, our RPCD uses a gradient update 
for each coordinate, instead of exact minimization.
We prove that for smooth strongly convex functions,
RPCD has a tight worst-case iteration complexity of $ 
\Theta\!\left(\kappa_{\mathrm{CD}}\log(1/\varepsilon)\right)
$, matching that of RCD. This implies that the randomly permuted updating order of RPCD closes the (at least) $O\!\left(n^2\right)$-gap of the worst-case iteration complexity of CCD. 

A major technical ingredient  is a Moreau envelope analysis framework that first bounds the expected progress of random coordinate sweeps and then derives convergence rates using strong convexity.

\subsection{More Related Work}
In classical literature such as \cite{Tseng2001BlockCD},
randomly permuted CD, as well as many other update orders, is viewed as a special case of ``essentially cyclic'' methods. There is no special treatment to the update orders.

\citet{Nesterov2012Coordinate} initiated the study of 
a special update order for CD: independent randomization.
Later works such as \citet{BeckTetruashvili2013BCD,SunHong2015ImprovedCyclic}
start to analyze the special class of CCD.
Note that CCD and RPCD both sweep all coordinates in one epoch. 
Their differences are: CCD uses the same order in different epochs, while RPCD use potentially different orders in different epochs. 
Another related update order  is symmetric Gauss-Seidel (sGS) 
\cite{Axelsson1994,chen2017efficient,li2019block},
which use two opposite orders in consecutive epochs. 
Note that the convergence rate results of \citet{BeckTetruashvili2013BCD,SunHong2015ImprovedCyclic}
on CCD actually apply to RPCD and sGS-CD as well, since the proofs
just require one sweep of coordinates in one epoch 
but have no requirement on whether the update orders 
in different epochs are the same or not.
\citet{SunYe2021WorstCaseCyclic} showed that the worst-case complexity of CCD can be $O(n^2)$ times slower than RCD,
and \cite{XiaoXiaoSun2021} showed that the worst-case complexity of sGS-CD can be $O(n^2)$ times slower than RCD.
What remains unknown is whether random permutation coordinate descent (RPCD) can also be $O(n^2)$ times slower than RCD, or whether its worst-case complexity is comparable to that of RCD.

\citet{LeeWright2019RandomPermutations,WrightLee2020Analyzing}
analyzed RPCD on a worst-case family for CCD and related quadratic
problems, showing that random permutations avoid the slow convergence
of cyclic updates on these specific quadratic problems. More recently, \citet{KimLeeYun2025RPCD} established
a strict comparison between the RPCD contraction upper bound and the
uniform RCD lower bound for a class of quadratics with
permutation-invariant structure. They also conjectured that this class
contains the worst cases of RPCD among positive-definite quadratics.
These analyses, as well as the RPCD bounds of
\citet{SunLuoYe2020RandomPermutation}, concern strongly convex quadratic objectives.
They do not establish a dimension-free complexity bound for RPCD on
general smooth strongly convex functions. Our Moreau envelope analysis
gives such a bound and matches the worst-case complexity order of RCD with the same coordinate stepsizes $1/L_i$.
A three-dimensional quadratic example provides the matching lower bound.

\citet{RechtRe2012NCAGM} is among the earliest pieces of literature to analyze random permutation in iterative algorithms, though it is aimed at SGD.
It translates the problem to a Matrix AM-GM inequality 
\citet{RechtRe2012NCAGM}: compare noncommuting matrix products generated by sampling with and without replacement.
This clean mathematical problem attracts attention from many researchers. 
Positive results include the three-factor case,
under a divisibility condition, due to \citet{Zhang2018MatrixAMGM}.
However, counter-examples were provided for several variants of the matrix AM-GM inequality \citep{LaiLim2020NCAGMFalse,DeSa2020ReshufflingNotAlways}, with De Sa also giving stochastic gradient examples in which reshuffling is slower. 
\citet{SunLuoYe2020RandomPermutation} proposed a variant of the matrix AM-GM inequality for projection matrices, which can help analyze RP-CD. 
It proved a weak version of this matrix AM-GM inequality, which leads to an improved convergence rate of $O(n \kappa_{\rm CD}\log 1/\varepsilon$).
Nevertheless, the result is only proved for expected iterate, and there is still a gap with RCD in the order of a factor $n$. 

There is a parallel line of work on random permutation (a.k.a. random reshuffling) for finite-sum stochastic optimization.
Analyses of random reshuffling have established finite-epoch improvements,
asymptotic gains, and matching limitations
\citep{Shamir2016WithoutReplacement,GurbuzbalabanEtAl2021WhyRR,HaochenSra2019FiniteEpochs,NagarajEtAl2019SGDo,SafranShamir2020HowGood,SafranShamir2021IllConditioned,NguyenEtAl2021UnifiedShuffling,ChaLeeYun2023ShufflingLower}.
The common mathematical feature is dependence within an epoch, and the
AM--GM viewpoint provides one bridge between the two areas.


\section{Problem setting and worst-case criteria}
\label{sec:preliminaries}

\subsection{Smooth strongly convex model and condition parameters}

We consider a continuously differentiable,
$\mu_0$-strongly convex function $f:\R^n\to\R$. Namely, we have
\begin{equation}\label{eq:strong-convexity}
 f(y)\ge f(x)+\langle\nabla f(x),y-x\rangle
       +\frac{\mu_0}{2}\norm{y-x}_2^2,
 \qquad x,y\in\R^n.
\end{equation}
Let $x^\star$ be its unique
minimizer and write $f^\star:=f(x^\star)$. Suppose further that coordinate $i$
has smoothness constant $L_i>0$, in the sense that
\begin{equation}\label{eq:coordinate-smoothness-original-paper}
 f(x+te_i)
 \le f(x)+t\nabla_i f(x)+\frac{L_i}{2}t^2,
 \qquad x\in\R^n,\quad t\in\R,\quad 1\le i\le n.
\end{equation}

We consider CD for minimizing $f$ using the large coordinate stepsizes $1/L_i$, namely, one step of CD has the updating form 
\begin{equation}\label{eq:CD form}
x' = x - \frac{1}{L_i} \nabla_i f(x) e_i,
\end{equation}
where $e_i$ is a vector with only the $i$-th entry being $1$
and other entries being $ 0$. 
The large-stepsize CD update \eqref{eq:CD form} can be viewed as designed to minimize the coordinate quadratic
upper model in \eqref{eq:coordinate-smoothness-original-paper}.

\paragraph{Coordinate normalization.}  
The coordinate stepsizes $1/L_i$ determine the scaling relevant to the
convergence analysis. In particular, averaging the coordinate decrease
over a uniformly sampled index $i$ gives \citep[Theorem~2]{Nesterov2012Coordinate}
\[
 \E_i[f(x')\mid x]
 \le f(x)-\frac{1}{2n}
       \sum_{i=1}^n\frac{[\nabla_i f(x)]^2}{L_i}.
\]
Replacing this weighted sum by
$\norm{\nabla f(x)}_2^2/\max_i L_i$ leads to the coarser condition
parameter $\max_i L_i/\mu_0$ and can lose the benefit of coordinate scaling. To retain this information, we use the geometry of the
classical uniform RCD analysis
\citep[Theorem~2]{Nesterov2012Coordinate}, expressed in Euclidean
coordinates through a diagonal change of variables.
Let us set
\[
 D:=\Diag(L_1,\ldots,L_n),
 \qquad \norm{v}_D^2:=v^\top Dv,
\]
and define
\begin{equation}\label{eq:diagonal-normalization-paper}
 z:=D^{1/2}(x-x^\star),
 \qquad
 \widehat f(z):=f(x^\star+D^{-1/2}z)-f(x^\star).
\end{equation}

By chain rule, we have $\nabla_i \widehat f(z) = \frac{1}{\sqrt{L_i}} \nabla_i f(x) $. 
After changing the variable from $x$ to $z$, the update \eqref{eq:CD form} becomes 
\begin{equation}\label{eq:simple update z}
z'=z-\nabla_i\widehat f(z)e_i.
\end{equation}
To see this, we can compute 
\[
\begin{aligned}
z'
&= D^{1/2}(x' - x^\star) \\
&= z - \frac{1}{L_i}\nabla_i f(x)\,
D^{1/2}e_i \\
&= z - \frac{1}{\sqrt{L_i}}\nabla_i f(x)e_i
= z - \nabla_i \hat{f}(z)e_i.
\end{aligned}
\]

By chain rule again,
$\nabla\widehat f(z)=D^{-1/2}\nabla f(x)$, where
$x=x^\star+D^{-1/2}z$. Coordinate smoothness therefore gives
\[
\begin{aligned}
\widehat f(z+te_i)
&= f\left(x+\frac{t}{\sqrt{L_i}}e_i\right)-f^\star \\
&\le f(x)-f^\star
  +\frac{t}{\sqrt{L_i}}\nabla_i f(x)
  +\frac{L_i}{2}\left(\frac{t}{\sqrt{L_i}}\right)^2 \\
&= \widehat f(z)+t\nabla_i\widehat f(z)+\frac12 t^2.
\end{aligned}
\]
Thus every coordinate of $\widehat f$ is $1$-smooth.
Moreover, we denote the largest Euclidean strong-convexity parameter of $\widehat f$ by $\mu$, i.e.,
\begin{equation} \label{eq:normalized strong convexity}
\widehat f(w)
\geq \widehat f(z)+\langle\nabla\widehat f(z),w-z\rangle
  +\frac{\mu}{2}\|w-z\|_2^2.
\end{equation}
This parameter $\mu$ coincides with $\sigma_1(f)$ in the uniform RCD
analysis of \citet{Nesterov2012Coordinate}. Thus its reciprocal gives
the classical coordinate-descent condition parameter, which we define below. 

\paragraph{Normalized function class and condition parameters.} To align with the classical condition parameter for measuring complexity used in \cite{Nesterov2012Coordinate}, we therefore relabel $z$ as $x$ and $\widehat f$ as $f$, and work
with the normalized class of functions satisfying
\begin{equation}\label{eq:normalized function class}
\begin{gathered}
f\in C^1(\mathbb{R}^n)
\text{ is }\mu\text{-strongly convex},
\qquad \mu>0,\\
f\text{ is coordinatewise }1\text{-smooth},
\qquad x^\star=0,\qquad f^\star=f(0)=0.
\end{gathered}
\end{equation}
According to \eqref{eq:simple update z}, the coordinate update can be simply written as 
\begin{equation}\label{simple update x}
x' = x -\nabla_i f(x)e_i
\end{equation}
when applied to the normalized function class. In summary, applying the simplified CD update form \eqref{simple update x} to the normalized function class \eqref{eq:normalized function class} is equivalent to applying the original CD update \eqref{eq:CD form} to the original problem.

We define the coordinate-descent condition number associated with the classical
uniform RCD compelxity bound \cite{Nesterov2012Coordinate} as
\begin{equation}\label{eq:condition-parameters-paper}
 \kappaCD(f):=\frac1{\mu},
 \qquad 0<\mu\le1.
\end{equation}
The upper bound on $\mu$ follows by comparing
strong convexity and coordinate smoothness in \eqref{eq:normalized function class} along any coordinate line. 

Our complexity bounds for both RPCD and RCD will be based on this $\kappaCD$ for strongly convex functions, allowing an aligned comparison between these two methods.

\subsection{Epoch maps of RPCD}

For the normalized function class \eqref{eq:normalized function class}, we define the coordinate update map
\begin{equation}\label{eq:coordinate-map-paper}
 S_i(x):=x-\nabla_i f(x)e_i.
\end{equation}
An RPCD epoch draws a uniform permutation
$\sigma=(\sigma_1,\ldots,\sigma_n)$ and performs these $n$ updates in that
order, where permutations are independent across epochs.  Then, one can compactly write the epoch map as
\begin{equation}\label{eq:epoch-map-paper}
 T_\sigma:=S_{\sigma_n}\circ\cdots\circ S_{\sigma_1},
 \qquad x^+=T_\sigma(x).
\end{equation}
Let $x_K$ denote the iterate after $K$ epochs. 

By the coordinate smoothness
of $f$ with parameter $1$, we have 
\[
\begin{aligned}
f(S_i(x))
&= f\bigl(x-\nabla_i f(x)e_i\bigr) \\
&\le f(x)-[\nabla_i f(x)]^2
  +\frac12[\nabla_i f(x)]^2 \\
&= f(x)-\frac12[\nabla_i f(x)]^2.
\end{aligned}
\]
Rearranging yields
\begin{equation}\label{eq:coordinate-decrease-paper}
f(x)-f(S_i(x))\ge \frac12[\nabla_i f(x)]^2.
\end{equation}
Thus the objective decreases on every update, both within and across
epochs.

For comparison, RCD chooses $i$ uniformly and independently at each update
and applies
\begin{equation}\label{eq:rcd-map-paper}
 z'=S_i(z),\qquad i\sim\operatorname{Unif}\{1,\ldots,n\}.
\end{equation}
One RPCD epoch and $n$ RCD updates both perform $n$ coordinate-gradient
updates with the same coordinate stepsizes; this aligned setting will be used throughout this paper.

\subsection{Expected function error and worst-case quantities}

We measure relative outer expected function error,
\[
 \frac{\E[f(x_K)-f^\star]}{f(x_0)-f^\star},
\]
which is a common criterion for RPCD and RCD. This criterion is invariant under normalization according to \eqref{eq:diagonal-normalization-paper}.
Hence, any bound on this criterion established for the normalized
function class \eqref{eq:normalized function class} also holds for the corresponding original problem.

For each normalized objective \(f\), let \(\mu(f)\) denote its largest strong-convexity parameter. For a given threshold \(0<\mu<1\), write \(\kappa_{\mathrm{CD}}=1/\mu\). For $0<\mu<1$, we define
\[
 \mathcal F_\mu^{(n)}
 :=\left\{f\in C^1(\R^n):
   f\text{ satisfies \eqref{eq:normalized function class}},\quad
   \mu(f)\ge\mu\right\}.
\]
The dimension-free worst-case
ratios after $K$ epoch-equivalents for RPCD and RCD are
\begin{align}
 R_K^{\RP}(\mu)
 &:={\sup_{n\ge2}}\ {\sup_{f\in\mathcal F_\mu^{(n)}}}\
 {\sup_{x_0\ne0}}
 \frac{\E[f(x_K)-f^\star]}{f(x_0)-f^\star},
 \label{eq:R-rpcd-paper}\\
 R_K^{\RC}(\mu)
 &:={\sup_{n\ge2}}\ {\sup_{f\in\mathcal F_\mu^{(n)}}}\
 {\sup_{z_0\ne0}}
 \frac{\E[f(z_{nK})-f^\star]}{f(z_0)-f^\star}.
 \label{eq:R-rcd-paper}
\end{align}
These ratios describe the worst-case performance of each fixed algorithm
over the stated dimensions, functions, and initializations.  For $\mathsf A\in\{\RP,\RC\}$ and
$0<\varepsilon<1$, let
\begin{equation}\label{eq:Kstar-paper}
 K_*^{\mathsf A}(\mu,\varepsilon)
 :=\min\{K\in\mathbb N_0:
 R_K^{\mathsf A}(\mu)\le\varepsilon\}
\end{equation}
be a deterministic worst-case accuracy threshold.  

Throughout this work, we work on the restriction $0<\mu<1$, equivalently $\kappaCD>1$, which corresponds to the
nontrivial strongly convex regime.  At $\mu=1$, one RPCD epoch reaches the minimizer
exactly; and hence we exclude this endpoint case to ease the presentation.

\section{Tight Complexity of RPCD}
\label{sec:upper}

In this section, we provide a tight worst-case complexity analysis for RPCD and compare it with RCD. The main technical ingredient is a comparison between the expected decrease of one
randomly permuted coordinate sweep and a parameterized Moreau envelope
gap. In the following subsection, we establish this technique. 

\subsection{A random permutation Moreau envelope inequality}

For a coordinate index set $S\subseteq\{1,\ldots,n\}$ and an admissible parameter $\tau\ge0$,
we define the coordinate-restricted envelope and its gap by
\begin{equation}\label{eq:restricted-envelope-paper}
 \begin{split}
  e_{\tau,S}f(x)&:=\min_{z:\,z_{S^c}=x_{S^c}}
       \left\{f(z)+\frac\tau2\norm{z-x}_2^2\right\},\\
  G_{\tau,S}(x)&:=f(x)-e_{\tau,S}f(x).
 \end{split}
\end{equation}
Here, $S^c$ denotes the complement of $S$ in $\{1,\ldots,n\}$.
The minimization is over $z_S$, with $z_{S^c}$ fixed at $x_{S^c}$. It is clear that $e_{\tau,\varnothing}f(x)=f(x)$ and $G_{\tau,\varnothing}(x)=0$. Let us mention that the parameter $\tau$ is used only in the analysis; it does not change the coordinate stepsizes and requires no proximal computation by the algorithm.  

Let $m:=|S|$ and let
$\pi=(\pi_1,\ldots,\pi_m)$ be a uniformly random permutation of $S$.
Using the coordinate update maps in
\eqref{eq:coordinate-map-paper}, define the terminal point and
the expected decrease by
\begin{equation}\label{eq:subset-expected-decrease}
x_\pi := (S_{\pi_m}\circ\cdots\circ S_{\pi_1})(x),
\qquad
\Delta_S(x) := \mathbb E_\pi\bigl[f(x)-f(x_\pi)\bigr].
\end{equation}
Here, $x$ is fixed, and the expectation is taken over the
random update order $\pi$, with each coordinate in $S$
updated exactly once.
For $S=\varnothing$, set $\Delta_\varnothing(x)=0$.


\begin{lemma}[Random permutation Moreau envelope inequality]
\label{lem:moreau-epoch-paper}
Let $f:\R^n\to\R$ be continuously differentiable, with every coordinate
$1$-smooth.  Suppose that, for some $\mu\ge0$,
\begin{equation}\label{eq:1st order lower bound}
 f(y)\ge f(x)+\langle\nabla f(x),y-x\rangle
              +\frac\mu2\norm{y-x}_2^2
 \qquad(x,y\in\R^n),
\end{equation}
where $\mu=0$ means convexity.  If
\begin{equation}\label{eq:envelope-admissibility-paper}
 \tau\ge0,\qquad \tau+\mu\ge\frac12,
\end{equation}
then the minima in \eqref{eq:restricted-envelope-paper} are attained
uniquely and, for every $x\in\R^n$ and every $S\subseteq\{1,\ldots,n\}$,
\begin{equation}\label{eq:restricted-moreau-decrease-paper}
 \Delta_S(x)\ge\frac12G_{\tau,S}(x).
\end{equation}
Consequently, one uniformly permuted full sweep satisfies
\begin{equation}\label{eq:moreau-epoch-paper}
 \E_\sigma\bigl[f(x)-f(T_\sigma(x))\bigr]
 \ge\frac12\bigl[f(x)-e_\tau f(x)\bigr].
\end{equation}
In particular, $\tau=1/2$ is admissible for every convex $f$.  The choice
$\tau=0$ is admissible when $\mu\ge1/2$; in this case $e_0f(x)=f^\star$.
\end{lemma}

\begin{proof}
On each nonempty coordinate subspace, the coordinate-restricted  objective defining
$e_{\tau,S}f(x)$ is $(\mu+\tau)$-strongly convex.  The strong-convexity
lower model at $x$ also makes it coercive on that subspace.  Since
$\mu+\tau\ge1/2$, it has a unique minimizer even when $\tau=0$.

We prove \eqref{eq:restricted-moreau-decrease-paper} by induction on
$|S|$, simultaneously for all starting points $x$.  The result is
immediate for $S=\varnothing$.  Suppose it holds for subsets of size
$m-1$, and fix $S$ with $|S|=m\ge1$.

Let $z$ minimize the coordinate-restricted objective and set $d:=x-z$.  Then
$d_{S^c}=0$, and first-order optimality on the free coordinates gives
\begin{equation}\label{eq:restricted-prox-optimality-paper}
 \nabla_i f(z)=\tau d_i,\qquad i\in S.
\end{equation}
For each $i\in S$, let us simplify the notation by setting
\[
 q_i:=\nabla_i f(x),\qquad
 y^{(i)}:=S_i(x)=x-q_ie_i,\qquad
 \delta_i:=f(x)-f(y^{(i)}).
\]
By the descent property of CD \eqref{eq:coordinate-decrease-paper}, we have
\begin{equation}\label{eq:first-coordinate-decrease-paper}
 \delta_i\ge\frac12q_i^2.
\end{equation}

The point $w^{(i)}:=z+(d_i-q_i)e_i$ is feasible for
$e_{\tau,S\setminus\{i\}}f(y^{(i)})$: its $i$-th coordinate is
$y_i^{(i)}$, and outside $S$ both $w^{(i)}$ and $z$ agree with $x$.  Coordinate
smoothness at $z$ and \eqref{eq:restricted-prox-optimality-paper} give
\[
 f(w^{(i)})\le f(z)+\tau d_i(d_i-q_i)+\frac12(d_i-q_i)^2.
\]
Moreover,
\[
 \norm{w^{(i)}-y^{(i)}}_2^2=\norm{z-x}_2^2-d_i^2.
\]
These two equations, together with that $w^{(i)}$ is a feasible point for $e_{\tau,S\setminus\{i\}}f(y^{(i)})$, provide
\begin{align}
 e_{\tau,S\setminus\{i\}}f(y^{(i)}) &\leq f(w^{{i}}) + \frac{\tau}{2} \|w^{{i}} - y^{(i)}\|^2_2  \nonumber \\
 & \leq f(z) + \frac{\tau}{2} \|z-x\|^2_2 +\tau d_i(d_i-q_i)
              +\frac12(d_i-q_i)^2-\frac\tau2d_i^2 \nonumber\\
 &= e_{\tau,S}f(x)+\tau d_i(d_i-q_i)
              +\frac12(d_i-q_i)^2-\frac\tau2d_i^2 \nonumber\\
 &=e_{\tau,S}f(x)+\frac{\tau+1}{2}d_i^2
              -(\tau+1)d_iq_i+\frac12q_i^2,
 \label{eq:restricted-envelope-transfer-paper}
\end{align}
where the third line follows from that $z$ is the minimizer for $e_{\tau,S}f(x)$. 
Combining the definition of the envelope-gap in \eqref{eq:restricted-envelope-paper} and \eqref{eq:restricted-envelope-transfer-paper} yields
\begin{equation}\label{eq:restricted-gap-transfer-paper}
 \begin{split}
 G_{\tau,S\setminus\{i\}}(y^{(i)})
 \ge G_{\tau,S}(x)-\delta_i
       -\frac{\tau+1}{2}d_i^2
       +(\tau+1)d_iq_i-\frac12q_i^2.
 \end{split}
\end{equation}

Let $\pi$ and $x_\pi$ be defined as in \eqref{eq:subset-expected-decrease}. 
For each $i\in S$, exactly $(m-1)!$ of the $m!$ permutations
start with $i$, so $\mathbb P(\pi_1=i)=1/m$.
Conditioned on $\pi_1=i$, the first update gives
$y^{(i)}=S_i(x)$, and the remaining order is a uniformly random
permutation of $S\setminus\{i\}$.
Thus, by the definition of $\Delta_{S\setminus\{i\}}$,
\begin{equation}\label{eq:conditional expectation on i}
\begin{aligned}
\mathbb E_\pi\bigl[f(x)-f(x_\pi)\mid \pi_1=i\bigr]
&= \delta_i
 + \mathbb E_\pi\bigl[
     f(y^{(i)})-f(x_\pi)\mid \pi_1=i
   \bigr] \\
&= \delta_i+\Delta_{S\setminus\{i\}}(y^{(i)}).
\end{aligned}
\end{equation}
We can further compute
\begin{align}\label{eq:decrease lower bound}
 \Delta_S(x)
 &=\frac1m\sum_{i\in S}
      \bigl[\delta_i+\Delta_{S\setminus\{i\}}(y^{(i)})\bigr] \nonumber\\
 &\ge\frac1m\sum_{i\in S}
      \left[\delta_i+\frac12G_{\tau,S\setminus\{i\}}(y^{(i)})\right] \nonumber\\
 &\ge\frac12G_{\tau,S}(x)
   +\frac1m\sum_{i\in S}
      \left[\frac12\delta_i-\frac14q_i^2
       +\frac{\tau+1}{2}d_iq_i-\frac{\tau+1}{4}d_i^2\right] \nonumber\\
 &\ge\frac12G_{\tau,S}(x)
   +\frac{\tau+1}{2m}
      \left[\langle\nabla f(x),d\rangle-\frac12\norm{d}_2^2\right].
\end{align}
Here, the first equality is by averaging the conditional expectations \eqref{eq:conditional expectation on i} over $i\in S$
with weights $1/m$. The first inequality is by the induction hypothesis at each starting point $y^{(i)}$, as it applies at every starting point. The second inequality follows from the envelope-gap estimate \eqref{eq:restricted-gap-transfer-paper}. The last step uses \eqref{eq:first-coordinate-decrease-paper} and
$d_{S^c}=0$.

Applying the assumed first-order lower bound \eqref{eq:1st order lower bound} to $(x,z)$ and
$(z,x)$ and summing them up gives the following inequality, which remains
valid for $\mu=0$:
\[
 \langle\nabla f(x)-\nabla f(z),x-z\rangle
 \ge\mu\norm{x-z}_2^2.
\]
Together with \eqref{eq:restricted-prox-optimality-paper}, this implies
\[
 \langle\nabla f(x),d\rangle
 \ge(\tau+\mu)\norm{d}_2^2.
\]
The last term in \eqref{eq:decrease lower bound} is therefore at least
\[
 \frac{\tau+1}{2m}
      \left(\tau+\mu-\frac12\right)\norm{d}_2^2\ge0,
\]
as we require $\tau+\mu \geq \frac{1}{2}$ in \eqref{eq:envelope-admissibility-paper}. This proves the induction step.  Taking $S=\{1,\ldots,n\}$ proves
\eqref{eq:moreau-epoch-paper}.
\end{proof}

\subsection{Upper Complexity Bound}

With the developed Moreau envelope analysis technique, we establish the upper complexity bound for RPCD.

\begin{theorem}[contraction of RPCD]
\label{thm:upper-main-paper}
Under \eqref{eq:normalized function class}, for every initialization $x_0$, every
integer $K\ge0$, and \(0<\mu=\mu(f)<1\), we have
\begin{equation}\label{eq:upper-energy-paper}
 \E[f(x_K)-f^\star]
 \le\bar\rho_\mu^K[f(x_0)-f^\star],
 \qquad
 \bar\rho_\mu=1-\min\!\left\{\mu,\frac12\right\}.
\end{equation}
In particular, for $0<\mu\le1/2$,
\begin{equation}\label{eq:strong-rpcd-small-mu-paper}
 \E[f(x_K)-f^\star]
 \le(1-\mu)^K[f(x_0)-f^\star]
 \le e^{-\mu K}[f(x_0)-f^\star].
\end{equation}
\end{theorem}

\begin{proof}
Fix an epoch-starting point $x$.  For every $\tau\ge0$, set $t := {\mu} / ({\mu+\tau})$ and $\bar z := (1-t)x + tx^\star$. By the definition of Moreau envelope and strong convexity, we have 
\begin{align*}
e_{\tau} f(x)
&\le
f(\bar z) + \frac{\tau}{2}\|\bar z-x\|^2 \\ 
&\le
(1-t)f(x) + t f^\star
+
\frac{\tau t^2-\mu t(1-t)}{2}
\|x-x^\star\|^2 \\
&=
(1-t)f(x) + t f^\star.
\end{align*}
Rearranging gives
\begin{equation}\label{eq:moreau-gap-strong-convexity-paper}
 f(x)-e_\tau f(x)\ge\frac{\mu}{\mu+\tau}[f(x)-f^\star].
\end{equation}

Choose
\begin{equation}\label{eq:strong-optimal-envelope-parameter-paper}
 \tau:=\max\!\left\{\frac12-\mu,0\right\}.
\end{equation}
Then $\tau+\mu\ge1/2$, so Lemma~\ref{lem:moreau-epoch-paper} and
\eqref{eq:moreau-gap-strong-convexity-paper} give
\begin{align*}
 \E[f(x^+)-f^\star\mid x] &= \E[f(x^+)- f(x) + f(x) - f^\star \mid x]\\
 &\le f(x)-f^\star-\frac12[f(x)-e_\tau f(x)]\\
 &\le\left(1-\frac{\mu}{2(\mu+\tau)}\right)[f(x)-f^\star]\\
 &=\bar\rho_\mu[f(x)-f^\star].
\end{align*}
Here, $x^+ = T_\sigma(x)$ and $\mu/[2(\mu+\tau)]=\min\{\mu,1/2\}$.  Telescoping the conditional
expectations proves \eqref{eq:upper-energy-paper}, and
$1-\mu\le e^{-\mu}$ gives \eqref{eq:strong-rpcd-small-mu-paper}. 
\end{proof}

\begin{corollary}[RPCD upper complexity]
\label{cor:upper-complexity-paper}
For every $0<\mu<1$ and integer $K\ge0$,
\begin{equation}\label{eq:rpcd-minimax-upper-paper}
 R_K^{\RP}(\mu)
 \le\bar\rho_\mu^K
 =\left(1-\min\!\left\{\frac1{\kappaCD},\frac12\right\}\right)^K,
 \qquad\kappaCD=\mu^{-1}.
\end{equation}
Consequently, for $0<\varepsilon<1$,
\begin{equation}\label{eq:rpcd-upper-stopping-paper}
 K_*^{\RP}(\mu,\varepsilon)
 \le\left\lceil\frac{\log(1/\varepsilon)}{-\log\bar\rho_\mu}\right\rceil
 \le\left\lceil\max\{\kappaCD,2\}\log\frac1\varepsilon\right\rceil.
\end{equation}
In particular, if $\kappaCD\ge2$, then
\begin{equation}\label{eq:rpcd-upper-stopping-rcd-matched-paper}
 K_*^{\RP}(\mu,\varepsilon)
 \le\left\lceil\kappaCD\log\frac1\varepsilon\right\rceil.
\end{equation}
\end{corollary}

\begin{proof}
Every \(f\in\mathcal F_\mu^{(n)}\) satisfies \(\mu(f)\ge\mu\). Hence \(\min\{\mu(f),1/2\}\ge\min\{\mu,1/2\}\), so \(\bar\rho_{\mu(f)}\le\bar\rho_\mu\). The case \(\mu(f)=1\) follows from exact convergence in one epoch.  Taking suprema in
\cref{thm:upper-main-paper} proves
\eqref{eq:rpcd-minimax-upper-paper}.  Solving the geometric bound gives
the first inequality in \eqref{eq:rpcd-upper-stopping-paper}.
Since
\[
 -\log\bar\rho_\mu
 \ge 1-\bar\rho_\mu
 =\min\{\mu,1/2\}
 =\frac1{\max\{\kappaCD,2\}},
\]
the remaining conclusions follow.
\end{proof}

\subsection{A matching lower bound and tight worst-case complexity}
\label{sec:minimax}

In this subsection, we construct a fixed 3-dimensional strongly convex quadratic example to show that the dependence on $\kappaCD$ and $\varepsilon$ in
\Cref{cor:upper-complexity-paper} is worst-case optimal.  Hence, no general strongly convex lower construction
is needed.  Fix $0<\mu<1$, and set
\[
 r:=1-\mu,
 \qquad
 Q_\mu:=
 \begin{bmatrix}
  1&r&0\\
  r&1&0\\
  0&0&1
 \end{bmatrix},
 \qquad
 u:=\begin{bmatrix}1\\-r\\0\end{bmatrix},
 \qquad
 v:=\begin{bmatrix}r\\-1\\0\end{bmatrix}.
\]
The vectors $u$ and $v$ are chosen so that every epoch of RPCD maps
$\operatorname{span}\{u\}\cup\operatorname{span}\{v\}$ into itself,
allowing an exact calculation of the expected contraction. Define
\begin{equation}\label{eq:sparse-beta-paper}
 \beta_\mu
 :=\frac{r^2+r^4}{2}
 =\frac{(1-\mu)^2\bigl(1+(1-\mu)^2\bigr)}{2}\in(0,1).
\end{equation}

\begin{theorem}[RPCD worst-case bounds]
\label{thm:rpcd-minimax-paper}
For RPCD applied to $f(x)=\tfrac12x^\top Q_\mu x$ from the
initialization $x_0=u$, we have for every integer $K\ge0$
\begin{equation}\label{eq:sparse-exact-decay-paper}
 \frac{\E[f(x_K)-f^\star]}{f(x_0)-f^\star}
 =\frac{\E\norm{x_K}_{Q_\mu}^2}{\norm{x_0}_{Q_\mu}^2}
 =\beta_\mu^K.
\end{equation}
Consequently, over the full smooth strongly convex class $\mathcal F_\mu^{(n)}$,
\begin{equation}\label{eq:rpcd-minimax-bounds-paper}
 \beta_\mu^K
 \le R_K^{\RP}(\mu)
 \le \bar\rho_\mu^K,
 \qquad K\ge0.
\end{equation}
\end{theorem}

\begin{proof}
The eigenvalues of $Q_\mu$ are $\mu$, $1$, and $2-\mu$, and its diagonal
entries are one.  Hence $f\in\mathcal F_\mu^{(3)}$ and
$\kappaCD(f)=\mu^{-1}$.  Its CD update maps are linear and can be represented as
\[
 S_i=I-e_ie_i^\top Q_\mu.
\]
The third coordinate remains zero along iterations.  Let us set 
$T_{12}:=S_2S_1$ and $T_{21}:=S_1S_2$ for the two possible relative orders
of updating coordinates $x_1$ and $x_2$. Direct calculation gives
\[
 T_{12}u=r^2u,
 \qquad T_{21}u=rv,
 \qquad T_{12}v=ru,
 \qquad T_{21}v=r^2v.
\]
These two orders each occur with probability $1/2$, and
\[
 \norm{u}_{Q_\mu}^2=\norm{v}_{Q_\mu}^2=1-r^2.
\]
Hence, whenever the current iterate lies in either
$\operatorname{span}\{u\}$ or $\operatorname{span}\{v\}$,
\[
 \E\bigl[\norm{x^+}_{Q_\mu}^2\mid x\bigr]
 =\frac{r^2+r^4}{2}\norm{x}_{Q_\mu}^2
 =\beta_\mu\norm{x}_{Q_\mu}^2.
\]
The union of these two one-dimensional subspaces is invariant after updating in each
epoch.  Telescoping the conditional expectation with
$f(x)=\tfrac12\norm{x}_{Q_\mu}^2$ proves
\eqref{eq:sparse-exact-decay-paper}.  Since this quadratic belongs to the
full function class $\mathcal F_\mu^{(n)}$, the lower bound in
\eqref{eq:rpcd-minimax-bounds-paper} follows from the definition of
$R_K^{\RP}(\mu)$, while the upper bound is
\eqref{eq:rpcd-minimax-upper-paper}.
\end{proof}

\begin{corollary}[tight worst-case complexity of RPCD]
\label{cor:rpcd-minimax-complexity-paper}
Let $\kappaCD=\mu^{-1}>1$ and $0<\varepsilon<1$.  Then
\begin{equation}\label{eq:rpcd-K-exact-paper}
 \left\lceil
  \frac{\log(1/\varepsilon)}{-\log\beta_\mu}
 \right\rceil
 \le K_*^{\RP}(\mu,\varepsilon)
 \le
 \left\lceil
  \frac{\log(1/\varepsilon)}{-\log\bar\rho_\mu}
 \right\rceil.
\end{equation}
For every fixed $\kappa_0>1$, uniformly over $\kappaCD\ge\kappa_0$ and
$0<\varepsilon<1$,
\begin{equation}\label{eq:rpcd-theta-uniform-paper}
 K_*^{\RP}(\mu,\varepsilon)
 =\Theta_{\kappa_0}\!\left(
  1+\kappaCD\log\frac1\varepsilon
 \right).
\end{equation}
\end{corollary}

\begin{proof}
Solving the two geometric bounds in
\eqref{eq:rpcd-minimax-bounds-paper} gives
\eqref{eq:rpcd-K-exact-paper}.  For the uniform order, note that
\[
 \beta_\mu
 =\frac{r^2(1+r^2)}2
 \ge r^3=(1-\mu)^3,
\]
since $(1+r^2)/2\ge r$.  Set $\mu_0:=\kappa_0^{-1}<1$.  For
$0<\mu\le\mu_0$,
\[
 -\log\beta_\mu
 \le3\log\frac1{1-\mu}
 \le\frac{3\mu}{1-\mu_0}.
\]
Together with $K_*^{\RP}(\mu,\varepsilon)\ge1$ and
\eqref{eq:rpcd-upper-stopping-paper}, this proves
\eqref{eq:rpcd-theta-uniform-paper}. 
\end{proof}

\subsection{Comparison with RCD}
\label{sec:rcd-comparison}

To place the RPCD bound in context, we record the uniform RCD benchmark
on the same smooth strongly convex class, under the same relative expected
function error criterion and the same normalized function class. Furthermore, one RPCD epoch is compared with $n$ RCD updates.

\begin{theorem}[RCD benchmark]
\label{thm:rcd-benchmark-paper}
Let $0<\mu<1$, $\kappaCD=\mu^{-1}$, and $0<\varepsilon<1$.  Then
\begin{equation}\label{eq:rcd-benchmark-complexity-paper}
 \left\lceil
  \frac{\kappaCD}{3}\log\frac1\varepsilon
 \right\rceil
 \le K_*^{\RC}(\mu,\varepsilon)
 \le
 \left\lceil
  \kappaCD\log\frac1\varepsilon
 \right\rceil.
\end{equation}
Consequently, uniformly over $\kappaCD>1$ and $0<\varepsilon<1$,
\begin{equation}\label{eq:rcd-benchmark-order-paper}
 K_*^{\RC}(\mu,\varepsilon)
 =\Theta\!\left(
  1+\kappaCD\log\frac1\varepsilon
 \right).
\end{equation}
\end{theorem}

\begin{proof}
Fix $n$ and $f\in\mathcal F_\mu^{(n)}$.  The standard CD
estimate \citep{Nesterov2012Coordinate,LuXiao2015RBCD}, obtained by
averaging \eqref{eq:coordinate-decrease-paper}, gives
\[
 \E_i[f(S_i(z))-f^\star\mid z]
 \le f(z)-f^\star-\frac1{2n}\norm{\nabla f(z)}_2^2.
\]
Strong convexity implies
\[
 f(z)-f^\star\le\frac1{2\mu}\norm{\nabla f(z)}_2^2.
\]
Indeed, minimize the strong-convexity quadratic lower model at $z$ over
its argument.  Therefore,
\[
 \E_i[f(S_i(z))-f^\star\mid z]
 \le\left(1-\frac\mu n\right)[f(z)-f^\star].
\]
After $nK$ updates, every fixed instance satisfies
\[
 \frac{\E[f(z_{nK})-f^\star]}{f(z_0)-f^\star}
 \le\left(1-\frac\mu n\right)^{nK}
 \le e^{-\mu K}.
\]
Taking the suprema over the dimension, function, and initialization gives
$R_K^{\RC}(\mu)\le e^{-\mu K}$, which proves the upper bound in
\eqref{eq:rcd-benchmark-complexity-paper}.

For the lower bound, use the same $Q_\mu,u,v$ as in the preceding
subsection and initialize RCD at $z_0=u$.  This quadratic belongs to
$\mathcal F_\mu^{(3)}$.  Its linear CD maps satisfy
\[
 S_1u=rv,\qquad S_2u=S_3u=u,
 \qquad
 S_2v=ru,\qquad S_1v=S_3v=v.
\]
Since $\norm{u}_{Q_\mu}=\norm{v}_{Q_\mu}$, every iterate remains in
$\operatorname{span}\{u\}\cup\operatorname{span}\{v\}$, and one RCD update
satisfies
\[
 \E_i[\norm{z'}_{Q_\mu}^2\mid z]
 =\alpha_\mu\norm{z}_{Q_\mu}^2,
 \qquad
 \alpha_\mu:=\frac{2+r^2}{3}
 =1-\frac{\mu(2-\mu)}{3}.
\]
Therefore,
\[
 R_K^{\RC}(\mu)
 \ge
 \frac{\E\norm{z_{3K}}_{Q_\mu}^2}{\norm{z_0}_{Q_\mu}^2}
 =\alpha_\mu^{3K}.
\]
Moreover, $\alpha_\mu\ge2/3$ and
\[
 -\log\alpha_\mu
 \le\frac{1-\alpha_\mu}{\alpha_\mu}
 =\frac{\mu(2-\mu)}{2+(1-\mu)^2}
 \le\mu.
\]
Thus $R_K^{\RC}(\mu)\le\varepsilon$ requires
$K\ge(\kappaCD/3)\log(1/\varepsilon)$, proving the lower bound.
The order statement follows together with
$K_*^{\RC}(\mu,\varepsilon)\ge1$.
\end{proof}

Combining \cref{cor:rpcd-minimax-complexity-paper,thm:rcd-benchmark-paper},
for every fixed $\kappa_0>1$, uniformly over $\kappaCD\ge\kappa_0$ and
$0<\varepsilon<1$,
\[
 K_*^{\RP}(\mu,\varepsilon),\ K_*^{\RC}(\mu,\varepsilon)
 =\Theta_{\kappa_0}\!\left(
  1+\kappaCD\log\frac1\varepsilon
 \right).
\]
Thus, on general smooth strongly convex functions, RPCD attains the same
order of worst-case complexity as uniform RCD. In particular, for any fixed constant $\delta >0$, $\kappaCD \geq 1+\delta$, and $\kappaCD\log\frac1\varepsilon \geq 1$, both methods have the tight iteration complexity
\[
  K_*^{\RP}(\mu,\varepsilon),\ K_*^{\RC}(\mu,\varepsilon) = \Theta
 \!\left(
  \kappaCD\log\frac1\varepsilon
 \right).
\]

\subsection{Quadratic specialization}
\label{sec:quadratic-special-case}

The preceding general results also apply to every strongly convex quadratic function, without
any assumption on the structure of its Hessian. Consider
\begin{equation}\label{eq:quadratic-original-paper}
 f(x)=\frac12x^\top Hx-b^\top x,
 \qquad H\in\R^{n\times n},\quad H\succ0.
\end{equation}
Taking $L_i=H_{ii}$, $D=\Diag(H)$, and $x^\star=H^{-1}b$, applying the
normalization in \eqref{eq:diagonal-normalization-paper} gives
\begin{equation}\label{eq:quadratic-normalization-paper}
 Q:=D^{-1/2}HD^{-1/2}\succ0,
 \qquad Q_{ii}=1,
 \qquad \widehat f(z)=\frac12z^\top Qz.
\end{equation}
Thus the condition parameter in \eqref{eq:condition-parameters-paper}
becomes
\begin{equation}\label{eq:quadratic-condition-paper}
 \underline\mu(Q):=\lambda_{\min}(Q),
 \qquad
 \kappaCD(Q):=
 \frac{\lambda_{\mathrm{avg}}(Q)}{\lambda_{\min}(Q)}
 =\frac1{\underline\mu(Q)},
\end{equation}
since $\tr(Q)=n$. As in \cref{sec:preliminaries}, we relabel the
normalized variable and objective as $x$ and $f$, and write
$\norm{x}_Q^2:=x^\top Qx$, which coincides with $2f(x)$.  

\begin{corollary}[Quadratic specialization]
\label{cor:quadratic-specialization-paper}
Let $Q\succ0$ have unit diagonal, $\mu=\underline\mu(Q) \in (0,1)$, and apply
RPCD to $f(x)=\tfrac12x^\top Qx$. For every initialization $x_0$ and
integer $K\ge0$,
\begin{equation}\label{eq:quadratic-upper-energy-paper}
 \E\norm{x_K}_Q^2
 \le\bar\rho_\mu^K\norm{x_0}_Q^2,
 \qquad
 \E\norm{x_K}_Q
 \le\bar\rho_\mu^{K/2}\norm{x_0}_Q,
 \qquad
 \bar\rho_\mu=1-\min\!\left\{\mu,\frac12\right\}.
\end{equation}
For $x_0\ne0$ and $0<\varepsilon<1$, the iteration complexity of the relative expected function
error is bounded by 
\begin{equation}\label{eq:quadratic-upper-complexity-paper}
 \left\lceil
  \max\{\kappaCD(Q),2\}\log\frac1\varepsilon.
 \right\rceil
\end{equation}
When $\kappaCD(Q)\ge2$, this complexity simplifies to $O(\kappaCD(Q)\log\frac1\varepsilon)$.
\end{corollary}

\begin{proof}
Since $Q_{ii}=1$, the update $S_i(x)=x-e_ie_i^\top Qx$ minimizes $f$
along coordinate $i$. For $0<\mu<1$, the squared-energy bound follows
from \Cref{thm:upper-main-paper} and
$f(x)=\tfrac12\norm{x}_Q^2$; the first-moment bound follows from
Jensen's inequality. The complexity estimate follows immediately from 
\Cref{cor:upper-complexity-paper}. 
\end{proof}

The dependence on conditioning and accuracy is already sharp on this
quadratic subclass. For $0<\mu<1$, define
\[
 \Qclass_\mu^{(n)}
 :=\{Q\in\mathbb S_{++}^n:
       \diag(Q)=\one,\ \lambda_{\min}(Q)\ge\mu\}.
\]
The matrix $Q_\mu$ and initialization in
\Cref{thm:rpcd-minimax-paper} give
\begin{equation}\label{eq:quadratic-worst-case-bounds-paper}
 \beta_\mu^K
 \le
 \sup_{n\ge2}\ \sup_{Q\in\Qclass_\mu^{(n)}}\ \sup_{x_0\ne0}
 \frac{\E\norm{x_K}_Q^2}{\norm{x_0}_Q^2}
 \le\bar\rho_\mu^K.
\end{equation}
Consequently, the tight worst-case complexity
\eqref{eq:rpcd-theta-uniform-paper} still holds even when the function class
is restricted to strongly convex quadratics. 

This specialization addresses the quadratic complexity question
without restricting the Hessian to a particular family.
\citet{SunYe2021WorstCaseCyclic} exhibited quadratic examples with an
$O(n^2)$ slowdown of CCD relative to RCD.
\citet{SunLuoYe2020RandomPermutation} obtained an
$O(n\kappaCD(Q)\log(1/\varepsilon))$ upper complexity bound for convergence of the
expected iterate on the unit-diagonal quadratic class.
In contrast, Corollary~\ref{cor:quadratic-specialization-paper} controls the
expected function error and has no extra dimension factor beyond
$\kappaCD$. 
Together with \eqref{eq:quadratic-worst-case-bounds-paper}
and \cref{thm:rcd-benchmark-paper}, it shows that RPCD has the same
worst-case complexity order as RCD on the full quadratic class. Therefore,
the additional $O(n^2)$ deterioration exhibited by CCD for quadratics shown in \citet{SunYe2021WorstCaseCyclic} is mitigated by the random permutation mechanism of RPCD.

\section{The Moreau envelope analysis framework}
\label{sec:moreau-framework}

Our Moreau envelope analysis framework in \Cref{lem:moreau-epoch-paper} has the main comparison between a
sequence of coordinate updates and a joint regularized minimization.
Its proof uses a restricted envelope for each set of remaining
coordinates, which utilizes the random permutation in RPCD to control the decrease over any remaining sweep. In this section, we express the resulting inequality in
Gauss--Seidel form for quadratics, and state the underlying argument
as a general comparison principle.

\subsection{An averaged Gauss--Seidel inequality}
\label{sec:moreau-gauss-seidel}

For $f(x)=\tfrac12x^\top Qx$ with $Q\succ0$ and unit diagonal, the
restricted envelope has an explicit quadratic form. Let $z$ and
$d=x-z$ be the minimizer of the coordinate-restricted envelope and the displacement, respectively, as defined in \Cref{lem:moreau-epoch-paper}, minimization over the free coordinates gives
\begin{equation}\label{eq:framework-quadratic-envelope-paper}
 \begin{split}
 d_S&=(Q_{SS}+\tau I)^{-1}(Qx)_S,\qquad d_{S^c}=0,\\
 G_{\tau,S}(x)
 &=\frac12(Qx)_S^\top(Q_{SS}+\tau I)^{-1}(Qx)_S.
 \end{split}
\end{equation}
The inverse of the full principal submatrix appears, rather than its
diagonal. Thus the reference decrease includes all interactions among
the remaining coordinates.

Let $P_\sigma e_j=e_{\sigma_j}$ and define the lower-triangular part
in the order $\sigma$, expressed in the original coordinates, by
\begin{equation}\label{eq:framework-gauss-seidel-factor-paper}
 B_\sigma
 :=P_\sigma\operatorname{tril}(P_\sigma^\top QP_\sigma)P_\sigma^\top,
 \qquad B_\sigma+B_\sigma^\top=Q+I.
\end{equation}
Here $\operatorname{tril}$ includes the diagonal. Identifying the
linear epoch map $T_\sigma$ with its matrix, the Gauss--Seidel
recurrence gives $B_\sigma(x-T_\sigma x)=Qx$. Since each coordinate
is changed exactly once, the vector $x-T_\sigma x$ collects the
coordinate gradients used during the sweep. Exact coordinate
minimization then gives
\begin{equation}\label{eq:framework-quadratic-sweep-energy-paper}
 \begin{split}
 T_\sigma&=I-B_\sigma^{-1}Q,\\
 f(x)-f(T_\sigma x)&=\frac12\norm{B_\sigma^{-1}Qx}_2^2.
 \end{split}
\end{equation}

\begin{proposition}[Averaged inverse Gauss--Seidel inequality]
\label{prop:framework-gauss-seidel-paper}
Let $Q\succ0$ have unit diagonal and let
$\mu=\lambda_{\min}(Q)$. For every $\tau\ge0$ with
$\tau+\mu\ge1/2$,
\begin{equation}\label{eq:framework-averaged-inverse-paper}
 \E_\sigma\!\left[B_\sigma^{-\top}B_\sigma^{-1}\right]
 \succeq\frac12(Q+\tau I)^{-1}.
\end{equation}
Equivalently,
\begin{equation}\label{eq:framework-averaged-energy-matrix-paper}
 \E_\sigma\!\left[T_\sigma^\top QT_\sigma\right]
 \preceq Q-\frac12Q(Q+\tau I)^{-1}Q.
\end{equation}
\end{proposition}

\begin{proof}
Apply Lemma~\ref{lem:moreau-epoch-paper} with
$S=\{1,\ldots,n\}$. Equations
\eqref{eq:framework-quadratic-envelope-paper} and
\eqref{eq:framework-quadratic-sweep-energy-paper} imply, for every $x$,
\[
 (Qx)^\top\E_\sigma\!\left[B_\sigma^{-\top}B_\sigma^{-1}\right](Qx)
 \ge\frac12(Qx)^\top(Q+\tau I)^{-1}(Qx).
\]
Since $Q$ is invertible, this is
\eqref{eq:framework-averaged-inverse-paper}. Moreover,
\eqref{eq:framework-quadratic-sweep-energy-paper} gives the exact
identity
\[
 Q-T_\sigma^\top QT_\sigma
 =QB_\sigma^{-\top}B_\sigma^{-1}Q.
\]
Taking expectations and using congruence by $Q$ proves the equivalence
with \eqref{eq:framework-averaged-energy-matrix-paper}.
\end{proof}

This proposition is the quadratic form of the Moreau envelope
comparison. The order-dependent
triangular solves are compared directly with a regularized joint
solve. The lower bound is uniform over all positive-definite
unit-diagonal $Q$ and all vectors $Qx$, although it need not hold for
each fixed order separately. In particular, it concerns the expected
squared energy through $\E[T_\sigma^\top QT_\sigma]$, rather than the
mean map $\E[T_\sigma]$.

The distinction from analyses of structured quadratic families is
that no special permutation symmetry/structured Hessian family is assumed to evaluate the matrix average.
The family-specific analyses of
\citet{LeeWright2019RandomPermutations,WrightLee2020Analyzing} establish
favorable RPCD behavior on particular Hessians; here the envelope
provides a comparison valid for an arbitrary Hessian. Random
permutation does not alter the spectrum of $Q$, whereas its role in
\eqref{eq:framework-averaged-inverse-paper} is to guarantee that a
sweep realizes a constant fraction of the joint regularized decrease
in expectation, without an additional dimension loss.
Finally,
\[
 Q(Q+\tau I)^{-1}Q\succeq\frac{\mu}{\mu+\tau}Q,
\]
so \eqref{eq:framework-averaged-energy-matrix-paper} yields the
contraction factor $1-\mu/[2(\mu+\tau)]$. Choosing $\tau$ as in
\eqref{eq:strong-optimal-envelope-parameter-paper} recovers
Corollary~\ref{cor:quadratic-specialization-paper}.

\subsection{A random-sweep comparison principle}
\label{sec:moreau-comparison-principle}

The proof of \Cref{lem:moreau-epoch-paper} uses a transfer estimate between successive
remaining sets and a nonnegative average remainder. These properties
can be stated without prescribing how the comparison gap is
constructed. The following proposition isolates this part of the
analysis; its Moreau envelope instance is
Lemma~\ref{lem:moreau-epoch-paper}.

\begin{proposition}[Random-sweep comparison principle]
\label{prop:framework-comparison-paper}
Let $f:\R^n\to\R$ be continuously differentiable and coordinatewise
$1$-smooth, and use the maps $S_i$ and the expected decreases
$\Delta_S$ defined in \eqref{eq:coordinate-map-paper} and
\eqref{eq:subset-expected-decrease}. Suppose there are nonnegative
functions $G_S:\R^n\to[0,\infty)$, indexed by
$S\subseteq\{1,\ldots,n\}$, with $G_\varnothing=0$, and a constant
$a>0$ such that the following conditions hold. For every $x$, every
nonempty $S$, and every $i\in S$, there is a remainder
$\eta_i(x,S)\in\R$ satisfying
\begin{equation}\label{eq:framework-abstract-transfer-paper}
 G_{S\setminus\{i\}}(S_i(x))
 \ge G_S(x)-a\bigl[f(x)-f(S_i(x))\bigr]+\eta_i(x,S),
\end{equation}
and these remainders obey
\begin{equation}\label{eq:framework-abstract-average-paper}
 \sum_{i\in S}\eta_i(x,S)\ge0.
\end{equation}
Then, for every $x$ and $S$,
\begin{equation}\label{eq:framework-abstract-sweep-paper}
 \Delta_S(x)\ge\frac1aG_S(x).
\end{equation}
\end{proposition}

\begin{proof}
The claim is immediate when $S=\varnothing$. Otherwise, let
$m=|S|$, let $\pi$ be a uniform permutation of $S$, and define
\[
 x^{(0)}:=x,\qquad x^{(t)}:=S_{\pi_t}(x^{(t-1)}),\qquad
 S_t:=S\setminus\{\pi_1,\ldots,\pi_t\}.
\]
Consider the accumulated decrease together with the remaining
comparison gap,
\begin{equation}\label{eq:framework-abstract-potential-paper}
 V_t:=f(x)-f(x^{(t)})+\frac1aG_{S_t}(x^{(t)}),
 \qquad 0\le t\le m.
\end{equation}
Conditioned on $\pi_1,\ldots,\pi_t$, the next coordinate is uniform on
$S_t$. Dividing \eqref{eq:framework-abstract-transfer-paper} by $a$
and averaging therefore gives, for $0\le t<m$,
\begin{equation}\label{eq:framework-abstract-drift-paper}
 \E[V_{t+1}-V_t\mid\pi_1,\ldots,\pi_t]
 \ge\frac1{a|S_t|}\sum_{i\in S_t}\eta_i(x^{(t)},S_t)\ge0.
\end{equation}
Since $V_0=a^{-1}G_S(x)$ and $V_m=f(x)-f(x_\pi)$, taking
expectations proves \eqref{eq:framework-abstract-sweep-paper}.
\end{proof}

To recover the Moreau envelope comparison, take
\begin{equation}\label{eq:framework-moreau-instance-paper}
 G_S=G_{\tau,S},\qquad a=2,\qquad
 \eta_i(x,S)=(\tau+1)\left(q_id_i-\frac12d_i^2\right),
\end{equation}
where $q_i=\nabla_i f(x)$ and $d=x-z$ is defined by the restricted
proximal point at $(x,S)$. The transfer condition
\eqref{eq:framework-abstract-transfer-paper} follows from
\eqref{eq:restricted-gap-transfer-paper} and
\eqref{eq:first-coordinate-decrease-paper}. The nonnegativity of the
remainder in \eqref{eq:decrease lower bound}, established at the end of
the proof of Lemma~\ref{lem:moreau-epoch-paper}, verifies
\eqref{eq:framework-abstract-average-paper}. Thus the lemma is the
$a=2$ instance of the comparison principle. The substantive ingredient
is the restricted-envelope construction and its transfer estimate;
the proposition isolates the sampling argument that propagates this
comparison through a sweep.

\paragraph{From a comparison gap to a convergence rate.}
The construction of $G_S$ and verification of the transfer conditions
are the substantive steps in applying the principle. Once they are
established, the remaining task is to relate $G_{\{1,\ldots,n\}}$ to
the desired error criterion. For example, if $f$ has a finite minimum
$f^\star$ and, for some $0<c\le a$,
\[
 G_{\{1,\ldots,n\}}(x)\ge c\,[f(x)-f^\star],\qquad x\in\R^n,
\]
then an independently and uniformly permuted epoch satisfies
\begin{equation}\label{eq:framework-error-contraction-paper}
 \E[f(x^+)-f^\star\mid x]
 \le\left(1-\frac ca\right)[f(x)-f^\star].
\end{equation}
For the Moreau gap, strong convexity provides
$c=\mu/(\mu+\tau)$ through
\eqref{eq:moreau-gap-strong-convexity-paper}, while the transfer
constant is $a=2$. Strong convexity thus has two distinct roles: it
permits a smaller $\tau$ in the averaged balance and converts the
resulting gap into function error. The sampling argument itself is
the same. The parameter $\tau$ and the restricted proximal points
serve only to certify these comparisons; they are not computed by
RPCD and do not modify its coordinate stepsizes.

\begin{remark}[Scope beyond strong convexity]
\label{rem:framework-weak-convexity-paper}
The abstract comparison principle does not assume convexity. In particular, for a convex but not necessarily strongly convex
function $f$ satisfying the same smoothness assumptions, taking
$\tau=1/2$ gives
$\Delta_S(x)\ge \tfrac12G_{1/2,S}(x)$ for every $x$ and $S$.
More generally, suppose $f$ is continuously differentiable,
coordinatewise $1$-smooth, and $f+(\gamma/2)\norm{\cdot}_2^2$ is
convex for some $\gamma\ge0$. If $\tau\ge\gamma+1/2$, the restricted
regularized problems are strongly convex and have unique minimizers.
The envelope transfer remains valid, and gradient hypomonotonicity
and proximal optimality give
\[
 \langle\nabla f(x),d\rangle
 \ge(\tau-\gamma)\norm{d}_2^2
 \ge\frac12\norm{d}_2^2.
\]
Thus \eqref{eq:framework-moreau-instance-paper} satisfies the same
transfer conditions, and
$\Delta_S(x)\ge\tfrac12G_{\tau,S}(x)$ holds in this weakly convex
setting as well. This is a sweep comparison; a nonconvex complexity
bound would additionally require a lower bound on $f$ and a relation
between the comparison gap and a stationarity measure.
\end{remark}

\section{Conclusion}
\label{sec:discussion}

We proved that RPCD has a tight iteration complexity of $\kappaCD\log  (1/\varepsilon)$, for minimizing both strongly convex quadratics and general smooth strongly convex functions. Notably, this complexity has the same order as that of RCD, therefore establishing that the random permutation of RPCD can fix the (at least) $O(n^2)$-gap of CCD relative to RCD, for general smooth strongly convex functions.  The key to our development is a Moreau envelope analysis framework that controls the RPCD's decrease by a coordinate-restricted Moreau envelope decrease. This framework can potentially be used to analyze RPCD for smooth convex and nonconvex functions.

\paragraph{AI disclosure and formal verification.}
The authors used OpenAI's GPT-5.6 Sol and GPT-6 Astra to assist in developing and refining
parts of the mathematical arguments.  
A companion Lean~4 development kernel-checks formalized proofs of the principal mathematical results; see \url{https://github.com/xiao-li-hub/rpcd-lean-verification}.  Its claim map records the formalization boundary;
literature and novelty claims are not machine-checked.

\bibliographystyle{plainnat}
\bibliography{RPCD-Paper}

\end{document}